\documentclass[12pt]{amsart}

\usepackage{fullpage}
\usepackage{colonequals}
\usepackage[all]{xy}

\usepackage{amssymb}
\usepackage{amsthm}
\usepackage{amsmath}
\usepackage{amsxtra}
\usepackage{mathtools}

\newcommand{\pf}[1]{\langle\!\langle#1\rangle\!\rangle}
\usepackage{halloweenmath}

\DeclareMathOperator{\Cl}{C^{\text{alt}}}

\DeclareMathOperator{\OO}{O}

\DeclareMathOperator{\Frac}{Frac}

\newtheorem{thm}{Theorem}
\newtheorem{prop}[thm]{Proposition}
\newtheorem{lemma}[thm]{Lemma}
\newtheorem{cor}[thm]{Corollary}
\theoremstyle{remark}
\newtheorem{remark}[thm]{Remark}

\theoremstyle{definition}

\begin{document}

\title{On an alternative algebra determined by a quartic curve of genus one}
\author{Athina Avrantini}
\maketitle

\begin{abstract}
    Let $k$ be a field of characteristic $\neq 2$. To each square-free quartic $\mathcal{C}: y^2=\gamma(x)$ over $k$, we associate an alternative (non-associative) $k-$algebra $A_\gamma$ and identify it with the alternative Clifford algebra of a ternary quadratic form. We prove that  $A_\gamma$ is locally free of rank eight over its center, which is a polynomial ring in two variables over $k$. We describe its octonion division quotients and show that their norm forms belong to the Witt kernel $W(k(\mathcal C)/k)$; every anisotropic nonstandard 3-fold Pfister form in the Witt kernel arises in this way.
\end{abstract}
\section{Introduction} 
Let $k$ be a field of characteristic different from 2, and let $\mathcal{C}$ be the smooth projective curve given by $$y^2= \gamma(x) = ax^4+bx^2+cx+d$$\\where $a\neq 0$ and $\gamma$ is square-free. We are interested in the Witt kernel \\$$W(k(\mathcal{C})/k)=\ker\bigl( W(k) \longrightarrow W(k(\mathcal{C}))\bigr),$$ \\ and particularly in the Pfister forms it contains. Forms in this Witt kernel are the ones that become hyperbolic over the function field. Shick's work \cite{shick} describes the 2-fold Pfister forms in the Witt kernel using rational points on the Jacobian of $\mathcal{C}$. Since 2-fold Pfister forms are quaternion norm
forms, this is equivalently a description of quaternion algebras
split by $k(\mathcal{C})$. \\\\
Haile and Han \cite{HaileHan2007}, working with irreducible quartics,
realized this relationship through an associative algebra $H_\gamma$,
defined by the coefficient relations in the formal identity
\[
 (rx^2+sx+t)^2=\gamma(x).
\]
They show that $H_\gamma$  has rank four over its center, which is the coordinate ring of an affine piece of the Jacobian. Furthermore, a quaternion division algebra
over $k$ is an image of $H_\gamma$ if and only if it splits over
$k(\mathcal{C})$. \\\\
For 3-fold Pfister forms, the 2-fold theory gives only part
of the picture. Following Sivatski \cite{Siv}, a Pfister form in the kernel is
\emph{standard} if it contains a 2-fold Pfister subform in the
kernel, and \emph{nonstandard} otherwise. Set
\begin{equation}\label{D}
 D(x)=x(b-x)^2-4adx+ac^2.
\end{equation}
Sivatski proves that every anisotropic
nonstandard 3-fold Pfister form in $W(k(\mathcal{C})/k)$ is isometric to
\begin{equation}\label{pf-family}
 \pf{a,e,\rho^2-D(e)/4},
 \qquad e\in k^\times,\quad \rho\in k,\quad \rho^2-D(e)/4\ne0.
\end{equation}
Conversely, each form in this family belongs to the Witt kernel.
Here we use the convention $\pf{u_1,\ldots,u_n}=\bigotimes_j\langle1,-u_j\rangle$.\\
\\Since 3-fold Pfister forms are octonion norms, we ask
whether Haile and Han's quartic relations also define an alternative algebra whose octonion
images realize Sivatski's parametrization \eqref{pf-family}. In Section 2, we recall the relevant properties of alternative algebras, alternative Clifford algebras, and Cayley–Dickson algebras. In Section 3, we define the alternative algebra $A_\gamma$ and identify it with the alternative Clifford algebra of a ternary quadratic form. We prove that its center is a polynomial ring in two variables over $k$ and that $A_\gamma$ is locally free of rank eight over its center. Finally, in Section 4, we describe the octonion division quotients of $A_\gamma$ and show that their norms realize every anisotropic nonstandard 3-fold Pfister form in the Witt kernel.

\section{Background on alternative algebras}\label{sec: background}
All algebras are unital, and all algebra homomorphisms preserve the
identity. 

\subsection{Alternative identities and the center}
For elements of a possibly nonassociative algebra, write
\[
 [u,v]=uv-vu,\qquad
 u\circ v=uv+vu,\qquad
 (u,v,w)=(uv)w-u(vw).
\]
These are the commutator, anticommutator, and associator respectively. An algebra is \emph{alternative} if
$(u,u,v)=(v,u,u)=0$ for all $u,v$. The associator is then alternating, and Artin's theorem asserts that any
two elements generate an associative subalgebra.

The \emph{nucleus} consists of elements that associate with every
pair of elements, and the \emph{center} consists of elements of the
nucleus that also commute with every element. Thus,
\[
 Z(A)=\{z\in A:[z,u]=0,\ (z,u,v)=0
                     \text{ for all }u,v\in A\},
\]
where alternation makes it enough to put $z$ in the first position.
To determine centrality, we use the Bruck–Kleinfeld criterion: if $S$ generates $A$, then
$z\in Z(A)$ if and only if
\begin{equation}\label{center-criterion}
 [z,u]=0,\qquad (z,u,v)=0\qquad(u,v\in S).
\end{equation}
In particular, commutation alone does not establish centrality.
\\
Alternative algebras satisfy the Moufang identities. We will use
\begin{equation}\label{moufang}
 (zu)(vz)=(z(uv))z
\end{equation}
and the consequences
\begin{equation}\label{altids}
 u\circ(u,v,w)=(u^2,v,w),\qquad
 (u,u\circ v,w)=(u^2,v,w).
\end{equation}
\subsection{Alternative Clifford algebras}
Let $V$ be a finite free module over a commutative ring $R$, and let
$q:V\to R$ be a quadratic form. The \emph{alternative Clifford
algebra} $\Cl(q)$ is the universal alternative $R$-algebra generated
linearly by $V$, with relations
\[
 v^2=q(v)1\qquad(v\in V).
\]
Equivalently, every $R$-linear map $f:V\to A$ to an alternative
$R$-algebra satisfying $f(v)^2=q(v)1_A$ extends uniquely to an
$R$-algebra homomorphism $\Cl(q)\to A$.

If $e_1,\ldots,e_n$ is a basis, the relations are
\[
 e_i^2=q(e_i)1,\qquad
 e_i\circ e_j=
 \bigl(q(e_i+e_j)-q(e_i)-q(e_j)\bigr)1\quad(i\ne j).
\]
Thus, an orthogonal basis gives pairwise anticommuting generators.
The usual Clifford algebra is obtained by imposing associativity.\\
The proof of the following lemma is essentially the same as in \cite{CV}, but we supply it here since they are working over a field instead of a ring. 
\begin{lemma}\label{discriminant}
Let $q$ be a quadratic form on a free module $V$ of rank three over a
commutative ring $R$ with $2\in R^\times$. In $\Cl(q)$, the expression
\[
 \delta(u,v,w)=u(vw)-(wv)u,\qquad u,v,w\in V,
\]
is trilinear and alternating. For a basis $u,v,w$ of $V$, it is
central. An invertible change of basis multiplies $\delta$ by the determinant
of that change.
\end{lemma}

\begin{proof}
Squares of vectors in $V$ are central scalars. Artin's theorem gives
\[
 \delta(u,v,v)=uv^2-v^2u=0,\qquad
 \delta(u,u,w)=u^2w-wu^2=0.
\]
Together with trilinearity, these identities imply alternation.

Since $v\circ w$ is scalar,
\[
 \delta(u,v,w)=u\circ(vw)-(v\circ w)u.
\]
Again using two-generator associativity, now for $u$ and $vw$,
\[
 [u,\delta(u,v,w)]=[u,u\circ(vw)]=[u^2,vw]=0.
\]
For the associator, \eqref{altids} gives
\[
 \begin{aligned}
 (u,v,\delta(u,v,w))
  &=(u,v,u\circ(vw))\\
  &=-(u,u\circ(vw),v)\\
  &=-(u^2,vw,v)=0.
 \end{aligned}
\]
The omitted scalar multiple of $u$ has zero associator with $u,v$.
Permuting the basis proves the same commutator and associator
identities for every generator and every pair of generators.
The criterion \eqref{center-criterion} proves centrality.
Finally, let $P$ be the matrix whose columns are the coordinates
of a new basis $u',v',w'$ relative to $u,v,w$.
Expanding by trilinearity, the terms with repeated basis vectors
vanish; by alternation, the remaining six terms give
\[
 \delta(u',v',w')=\det(P)\,\delta(u,v,w).
\]
\end{proof}
\subsection{Octonion algebras}
For a commutative domain $R$ with $2\in R^\times$ and
$\alpha,\beta\in R^\times$, let $Q=(\alpha,\beta)_R$ be the quaternion
algebra with basis $1,i,j,ij$, where $i^2=\alpha$, $j^2=\beta$,
and $ij=-ji$. For $h\in R$, write \\
\[
 \OO=(\alpha,\beta,h)_R=Q\oplus Q\ell,\qquad
 (p+q\ell)(u+v\ell)
   =(pu+h\bar vq)+(vp+q\bar u)\ell.
\]\\
Then, $\ell^2=h$, $\ell q=\bar q\ell$, and
$N(p+q\ell)=N_Q(p)-hN_Q(q)$. Over a field, $h\ne0$ gives an
octonion algebra with norm $N\simeq \pf{\alpha,\beta,h}$.
Over a ring, we use the term Cayley--Dickson algebra without requiring
$h$ to be a unit. In either case, the resulting algebra is alternative.
\section{The Alternative Algebra $A_\gamma$}\label{sec: construct}
Let $A_\gamma$ be the
alternative $k$-algebra generated by $r,s,t$ with relations
\begin{equation}\label{relations}
 r^2=a,\quad rs+sr=0,\quad s^2+rt+tr=b,\quad
 st+ts=c,\quad t^2=d.
\end{equation}

\begin{lemma}\label{central-X}
The element $s^2$ is central in $A_\gamma$.
\end{lemma}

\begin{proof}
We check both parts of the centrality criterion.

First, $s^2$ commutes with $s$. In the associative subalgebra
generated by $r,s$, the relation $rs=-sr$ gives
\[
 rs^2=(rs)s=-(sr)s=-s(rs)=s(sr)=s^2r.
\]
Similarly, in the subalgebra generated by $s,t$,
\[
 s^2t=s(st)=s(c-ts)=cs-s(ts)
          =cs-(st)s=(c-st)s=(ts)s=ts^2.
\]

Second, $(s^2,r,s)$ and $(s^2,s,t)$ vanish by two-generator
associativity. For the remaining pair, \eqref{altids} gives
\[
 (s^2,r,t)=(s,s\circ r,t)=0.
\]
Alternation handles the other orders and repeated generators.
Thus, by the Bruck-Kleinfeld criterion, $s^2$ is central.
\end{proof}
In view of the above, we equip \(A_\gamma\) with the \(k[X]\)-algebra structure defined by \(X\mapsto s^2\):
\begin{prop}\label{alt-cl}
The homomorphism $k[X]\to Z(A_\gamma)$ induces an isomorphism
\[
 A_\gamma\simeq\Cl(q_X),\qquad
 q_X(u,v,w)=au^2+Xv^2+dw^2+(b-X)uw+cvw.
\]
Here $\Cl(q_X)$ is taken over $k[X]$.
\end{prop}

\begin{proof}
For $u,v,w\in k[X]$, we have \begin{align*}
    (ur+vs+wt)^2&=u^2r^2+v^2s^2+w^2t^2+uv(rs+sr)+uw(rt+tr)+vw(st+ts)\\
    &=au^2+Xv^2+dw^2+(b-X)uw+cvw.
\end{align*}
The universal property then gives us a $k[X]$-algebra homomorphism
$\Cl(q_X)\to A_\gamma$ carrying the images of the three basis vectors to $r,s,t$.
Conversely, the three generators of $\Cl(q_X)$ satisfy
\eqref{relations}, since the square of its second generator is $X$.
They therefore define a homomorphism $A_\gamma\to\Cl(q_X)$.
The two maps fix the generators and $X$, and are clearly inverses of each other.
\end{proof}

\begin{remark}
    The ternary quadratic form satisfies $q_X(x^2,x,1)=\gamma(x)$. Its symmetric matrix is\\
\[
 M_X=
 \begin{pmatrix}
 a&0&(b-X)/2\\
 0&X&c/2\\
 (b-X)/2&c/2&d
 \end{pmatrix}
 \] and has determinant\\
 \[
 \det M_X=adX-\frac{ac^2}{4}-\frac{X(b-X)^2}{4}
         =-\frac{D(X)}{4}.
\]\\
Over $k[X,X^{-1}]$ diagonalization gives $q_X\simeq \langle a, X, -\frac{D(X)}{4aX}\rangle.$
\end{remark}

\begin{prop}\label{central-Y}
Set
\[
Y=\frac{r(st)-(ts)r}{2}.
\]
Then $Y$ is central in $A_\gamma$, and $X=s^2$ and $Y$ are
algebraically independent over $k$. Moreover,
\[
A_\gamma[X^{-1}]
\simeq
\left(a,X,Y^2-\frac{D(X)}{4}\right)_{k[X,X^{-1},Y]}.
\]
\end{prop}

\begin{proof}
By Proposition \ref{alt-cl}, we identify $A_\gamma$ with
$\Cl(q_X)$. Since $2Y=\delta(r,s,t)$, Lemma
\ref{discriminant} shows that $Y$ is central.

To prove algebraic independence, put $F=k(X)$. Extension of
scalars gives
\[
A_F:=A_\gamma\otimes_{k[X]}F
\simeq \Cl_F(q_X).
\]
Since $\det M_X=-D(X)/4\neq 0$, the form $q_X$ is nondegenerate
over $F$. Chapman--Vishne's theorem
\cite[Theorem 4.2]{CV} shows that its alternative discriminant
$\delta(r,s,t)=2Y$ is transcendental over $F$.
A polynomial relation between $X$ and $Y$ in $A_\gamma$
would give one in $A_F$. Transcendence of $Y$ over $F=k(X)$
forces every coefficient of that relation to vanish.
Thus, $X$ and $Y$ are algebraically independent over $k$.

The octonion presentation then follows from
the proof of \cite[Theorem 4.2]{CV}. We omit the calculations,
which use the same alternative identities over $k[X,X^{-1}]$, and check
that the elements inverted in their argument over fields are units
in $k[X,X^{-1}]$. In $A_\gamma[X^{-1}]$, set
\[
t_0=t-\frac{b-X}{2a}r-\frac{c}{2X}s.
\]
Then $r,s,t_0$ are pairwise orthogonal, with
\[
r^2=a,\qquad s^2=X,\qquad
t_0^2=-\frac{D(X)}{4aX}.
\]
This change of basis has determinant 1, so
\[
\delta(r,s,t_0)=\delta(r,s,t)=2Y.
\]
Let $Q=(a,X)_{k[X,X^{-1}]}$ and set
\[
\ell=\frac{[t_0,rs]}{2}.
\]
Chapman and Vishne's calculation gives
\[
\ell^2=Y^2+aXt_0^2=Y^2-\frac{D(X)}{4},
\qquad
\ell q=\overline{q}\,\ell
\quad(q\in Q),
\]
and
\[
t_0=-\frac{(Y+\ell)(rs)}{aX}.
\]
It follows that $t_0$, and hence $t$, lies in the $k[X,X^{-1},Y]$-subalgebra
generated by $Q$ and $\ell$. Thus, these generate
$A_\gamma[X^{-1}]$ over $k[X,X^{-1},Y]$.

The binary determinant denoted by $d_0$ in their proof is
\[
d_0=4r^2s^2-(r\circ s)^2=4aX.
\]
The only inverses used in their construction and its inverse
are those of $2$ and $d_0$. Both are units in $k[X,X^{-1}]$, so the same proof  gives
\[
A_\gamma[X^{-1}]
\simeq
\left(a,X,Y^2-\frac{D(X)}{4}\right)_{k[X,X^{-1},Y]}.
\]
\end{proof}

\begin{thm}\label{full-center}
The center of $A_\gamma$ is $k[X,Y]$, and $A_\gamma$ is locally
free of rank eight over its center.
\end{thm}

\begin{proof}
Put $R=k[X,Y]$. We construct a second presentation that covers
the points where $X=0$. Set
\[
 t_r=t-\frac{b-X}{2a}r,
 \qquad
 m=t_r^2=d-\frac{(b-X)^2}{4a}.
\]
Then $r\circ t_r=0$ and $s\circ t_r=c$. For
$\varepsilon\in\{1,-1\}$, put
\[
 v=s+\varepsilon t_r,
 \qquad
 U=v^2=X+m+\varepsilon c.
\]
At least one choice of $\varepsilon$ gives $U(0)\ne0$.
Indeed, otherwise $m(0)+c=m(0)-c=0$, so $c=0$ and
$d=b^2/(4a)$. This would give
\[
 \gamma(x)=a\left(x^2+\frac{b}{2a}\right)^2,
\]
contrary to squarefreeness. Fix such a choice of $\varepsilon$.

Over $k[X,U^{-1}]$, define
\[
 w=t_r-\frac{c+2\varepsilon m}{2U}\,v.
\]
The basis $r,v,w$ is orthogonal, and the change of basis from
$r,s,t$ has determinant one. Hence
\[
 \delta(r,v,w)=2Y,
 \qquad
 r^2=a,\quad v^2=U,\quad
 w^2=-\frac{D(X)}{4aU},
\]
where the last equality follows from
$\det M_X=-D(X)/4$.

We now apply the same Chapman--Vishne construction as in the
preceding proposition. The binary determinant is $4aU$, which
is a unit in $k[X,U^{-1}]$, and we obtain
\[
 A_\gamma[U^{-1}]
 \simeq
 \left(a,U,Y^2-\frac{D(X)}4\right)_{R[U^{-1}]}.
\]
More explicitly, the doubling generator
$\ell=\frac12[w,rv]$ satisfies
\[
 \ell^2=Y^2-\frac{D(X)}4,
 \qquad
 w=-\frac{(Y+\ell)(rv)}{aU}.
\]

Since $U(0)\ne0$, the elements $X$ and $U$ generate the unit
ideal in $R$. The two presentations show that $A_\gamma$ is
free of rank eight after inverting either $X$ or $U$.
It follows that $A_\gamma$ is locally free of rank eight
over $R$.

It remains to determine the center. In either presentation,
write the localized algebra as $Q\oplus Q\ell$ over its
scalar ring $S$. If $z=p+q\ell$ is central, then
\[
 0=[z,r]=[p,r]-2(qr)\ell.
\]
The direct-sum decomposition gives $qr=0$, hence $q=0$
because $r^2=a$ is a unit. Then $p$ commutes with $Q$, so
$p\in Z(Q)=S$. Therefore
\[
 Z(A_\gamma[X^{-1}])=R[X^{-1}],
 \qquad
 Z(A_\gamma[U^{-1}])=R[U^{-1}].
\]

Local freeness implies that $A_\gamma$ is torsion-free
over $R$. We may therefore view it inside
$A_\gamma\otimes_R\Frac(R)$, where the two center calculations
give
\[
 R\subseteq Z(A_\gamma)
 \subseteq R[X^{-1}]\cap R[U^{-1}]
 =R.
\]
The final equality holds because $X$ and $U$ are coprime.
Thus $Z(A_\gamma)=R$.
\end{proof}

\begin{remark}\label{associative-quotient}
The associative algebra $H_\gamma$ defined by \eqref{relations}
is the quotient of $A_\gamma$ by the ideal generated by all
associators. For irreducible $\gamma$, this is Haile and Han's
algebra. In the presentation of Proposition
\ref{central-Y},
\[
\ell=-\frac{(r,s,t)}2,\qquad
\ell^2=Y^2-\frac{D(X)}4.
\]
Thus, associativity forces $\ell=0$. Conversely, setting $\ell=0$
removes $Q\ell$ and imposes $4Y^2=D(X)$, leaving the associative
quaternion algebra
\[
H_\gamma[X^{-1}]\simeq
(a,X)_{k[X,X^{-1},Y]/(4Y^2-D(X))}.
\]
Haile and Han's central generator is
$z=(rt-tr)s-cr=-2Y$ in this quotient, so their Jacobian equation
$z^2=D(X)$ becomes $4Y^2=D(X)$ in our coordinates.
\end{remark}

\section{Octonion specializations and the Witt kernel}\label{sec: images}

We now specialize the central parameters $X,Y$ to obtain algebras over $k$. For $X\neq0$ and
$4Y^2\neq D(X)$, these are octonion algebras whose norms are
exactly the forms in \eqref{pf-family}.

\begin{thm}\label{octonion-specializations}
Let $e\in k^\times$ and $\rho\in k$, and assume
\[
\rho^2-\frac{D(e)}4\neq0.
\]
Then the central specialization
\[
\mathcal O_{e,\rho}:=A_\gamma/(X-e,Y-\rho)
\]
is the octonion algebra
\[
\mathcal O_{e,\rho}\simeq(a,e,\rho^2-\frac{D(e)}4)_k
\]
with norm
\[
N_{e,\rho}\simeq\pf{a,e,\rho^2-D(e)/4}
\in W(k(\mathcal C)/k).
\]
Every octonion division algebra over $k$ that is a quotient of
$A_\gamma$ is isomorphic to some $\mathcal O_{e,\rho}$.
\end{thm}

\begin{proof}
Since $e\neq0$, the quotient $A_\gamma/(X-e,Y-\rho)$ may be
computed after inverting $X$. Specializing the presentation in
Proposition \ref{central-Y} therefore gives
\[
\mathcal O_{e,\rho}\simeq(a,e,\rho^2-\frac{D(e)}4)_k,
\]
whose norm is $\pf{a,e,\rho^2-D(e)/4}$. This form belongs to
$W(k(\mathcal C)/k)$ by \cite[Proposition 3.2]{Siv}.

To prove the last assertion, let $\psi:A_\gamma\to\mathcal D$
be a surjective homomorphism onto an octonion division algebra.
Surjectivity and centrality give
\[
\psi(X)=e\in k,\qquad \psi(Y)=\rho\in k,
\]
since $Z(\mathcal D)=k$. Hence, $\psi$ factors through the central
specialization $A_\gamma/(X-e,Y-\rho)$. We show that $e\neq 0$ and
$\rho^2-D(e)/4\neq 0$

First, suppose that $e=0$. Then, $\psi(s)^2=e=0$ would imply
$\psi(s)=0$, because $\mathcal D$ is a division algebra.
But if $\psi(s)=0$, then $\mathcal D$ would be generated by $\psi(r),\psi(t)$ and
hence associative by Artin's theorem, a contradiction.

Now we can specialize Proposition \ref{central-Y}, and obtain an induced surjection
\[
\widetilde{\psi}:\left(a,e,\rho^2-\frac{D(e)}4\right)_k
\longrightarrow\mathcal D.
\]
The source is a Cayley--Dickson algebra of dimension eight,
with doubling generator $\ell\neq 0$ satisfying
$\ell^2=\rho^2-D(e)/4$. Since $\mathcal D$
also has dimension eight, $\widetilde{\psi}$ is an isomorphism. Hence, $\widetilde{\psi}(\ell)\neq 0$, which implies that $\widetilde{\psi}(\ell^2)=\widetilde{\psi}(\ell)^2 \neq 0$, since \(\mathcal D\) is a division algebra. Thus, $\rho^2-D(e)/4\neq0$, and $\mathcal D\simeq\mathcal O_{e,\rho}$.
\end{proof}
\begin{cor}
    Every anisotropic nonstandard 3-fold Pfister form in
$W(k(\mathcal C)/k)$ is the norm of an octonion division
quotient of $A_\gamma$.
\end{cor}
The algebra $A_\gamma$ thus provides a common framework for the
quaternionic and octonionic constructions associated with the
Witt kernel of a genus-one curve. Its associative quotient
recovers Haile and Han's algebra, while its octonion division
quotients realize every anisotropic nonstandard 3-fold Pfister
form in the kernel. In this way, the quartic relations underlying
the description of 2-fold Pfister forms also encode the
nonstandard 3-fold case. 
\bibliographystyle{alpha}
\nocite{}
\bibliography{bibliography}

\end{document}